\documentclass[11pt,a4paper,reqno]{amsart}
\usepackage[margin=26mm,top=27mm,bottom=27mm,headheight=14pt,headsep=8mm]{geometry}
\usepackage{amssymb,booktabs,xcolor}
\definecolor{inkblue}{RGB}{23,59,94}
\usepackage[colorlinks=true,linkcolor=inkblue,citecolor=inkblue,urlcolor=inkblue,
  pdftitle={A finitely presented simple group of cohomological dimension three},
  pdfauthor={},bookmarksnumbered=true]{hyperref}
\allowdisplaybreaks[1]
\newtheorem{theorem}{Theorem}[section]
\newtheorem{lemma}[theorem]{Lemma}
\newtheorem{prop}[theorem]{Proposition}
\newtheorem{cor}[theorem]{Corollary}
\theoremstyle{definition}
\newtheorem*{problem}{Problem 21.46}
\theoremstyle{remark}
\newtheorem{remark}[theorem]{Remark}
\newcommand{\Z}{\mathbb Z}
\newcommand{\F}{\mathbb F}
\newcommand{\Q}{\mathbb Q}
\newcommand{\si}{\mathbf i}
\newcommand{\sj}{\mathbf j}
\newcommand{\sk}{\mathbf k}
\newcommand{\dc}[2]{\Gamma_{[#1,#2]}}
\newcommand{\doi}[1]{\href{https://doi.org/#1}{\nolinkurl{#1}}}
\DeclareMathOperator{\Aut}{Aut}
\DeclareMathOperator{\Sym}{Sym}
\DeclareMathOperator{\Alt}{Alt}
\DeclareMathOperator{\PSL}{PSL}
\DeclareMathOperator{\SL}{SL}
\DeclareMathOperator{\PGL}{PGL}
\DeclareMathOperator{\GL}{GL}
\DeclareMathOperator{\cd}{cd}
\title[A simple group of cohomological dimension three]{A finitely presented simple group\\ of cohomological dimension three}
\subjclass[2020]{Primary 20F65, 20J06. Secondary 20E08, 20E32, 20E06}
\keywords{Finitely presented simple groups, cohomological dimension, amalgamated free products, tree lattices, commensurators}

\author{Wei Ji}
\address{School of Mathematics and Statistics, Guilin University of Technology, Guilin 541004, China}
\email{javeey@163.com}

\author{Zhiqi Xie}
\address{School of Mathematics and Statistics, Yulin University, Yulin 719000, China}
\email{zhiqi219@126.com}

\author{Jiang Yang}
\address{School of Mathematical Sciences, Guangxi Minzu University, Nanning 530006, China}
\email{yangjiangdy@126.com}
\thanks{Corresponding author: Jiang Yang.}
\date{}
\begin{document}
\begin{abstract}
We construct a torsion-free infinite simple group that admits a finite three-dimensional classifying space and contains a subgroup isomorphic to $\Z^3$. Its integral cohomological dimension is therefore three, answering Problem~21.46 of the Kourovka Notebook affirmatively. The group arises as an amalgam of a simple lattice in a product of two trees and an arithmetic lattice in a product of three trees. To see that this amalgam acts faithfully on a common tree factor, we show that the pointwise stabilizer of any nondegenerate segment in its Bass--Serre tree maps onto the product of two finite groups associated with the endpoints. Simplicity then follows from the normal subgroup theorem of Creutz and Shalom.
\end{abstract}
\maketitle

\section{Introduction}\label{sec:intro}

In 1951 Higman constructed the first finitely generated infinite simple group by passing to a simple quotient of a finitely presented group with no nontrivial finite quotients \cite{Higman}; his method, however, yields no finite presentation for the quotient. Thompson's groups $T$ and $V$, introduced in 1965, are both finitely presented and simple \cite[Sections~5 and~6]{CFP}. Yet both contain the half-turn of the circle (realized in $V$ by swapping the two half-intervals), an element of order two that forces their integral cohomological dimension to be infinite.

A natural way to control both relators and dimension is to construct a finite aspherical complex whose fundamental group is simple. Burger and Mozes \cite{BMan,BM2} realized this strategy via lattices in products of two trees, obtaining torsion-free simple groups of cohomological dimension two. Their examples also split as amalgams of finitely generated free groups over subgroups of finite index in both factors \cite[Theorem~5.5]{BM2}, settling a question of P.~M.~Neumann \cite[p.~5]{Neu} recorded as Problem~4.45(b) in the Kourovka Notebook \cite{K}. Rattaggi \cite{Rat} gave an explicit instance acting on a product of trees of degrees $12$ and $8$, and Radu \cite[Corollary~IV(i)]{Radu} later found a simple subgroup of index four inside a group acting simply transitively on the vertices of a product of two $6$-regular trees.

Two further constructions help clarify the role of the finiteness conditions involved. The finitely presented simple left-orderable groups of Hyde and Lodha \cite[Theorem~1.3 and the proof of Proposition~1.4]{HL} contain free abelian subgroups of arbitrarily large finite rank and hence have infinite integral cohomological dimension. In another direction, Petrosyan \cite[Theorem~1.2]{Pet} constructed finitely generated torsion-free simple groups of cohomological dimension $2n$ for every $n\geq 4$, relying on a common quotient construction of Fournier-Facio and Sun \cite[Theorem~3.1]{Pet}; here, however, only finite generation is obtained.

Requiring a finite presentation is thus the crux of the following problem, posed by F.~Fournier-Facio in the twenty-first edition of the Kourovka Notebook \cite[Problem~21.46]{K}.

\begin{problem}
Does there exist a finitely presented infinite simple group of finite cohomological dimension greater than two?
\end{problem}

We answer this question in the smallest possible dimension. Throughout the paper, cohomological dimension is taken over $\Z$.

\begin{theorem}\label{main}
There exists a torsion-free infinite simple group $\Gamma$ admitting a finite three-dimensional classifying space and containing a subgroup isomorphic to $\Z^3$. In particular, $\Gamma$ is finitely presented and $\cd_{\Z}\Gamma=3$.
\end{theorem}

We obtain $\Gamma$ as an amalgamated free product
\[
                         \Gamma=S*_{H}L,
\]
where $S$ is Radu's simple group and $L$ is the type-preserving subgroup of a quaternionic lattice constructed by Rungtanapirom, Stix, and Vdovina \cite{RSV}. Both factors act on the same $6$-regular tree $T$, while the edge group $H$ is free of rank five and acts freely on $T$ with two vertex orbits, sitting with infinite index in both $S$ and $L$.

Having infinite index on both sides is a delicate point. For free groups of finite rank, Neumann \cite[p.~5]{Neu} noted an observation made jointly with J.~Landman-Dyer: whenever the amalgamated subgroup is finitely generated, an infinite index on either side rules out simplicity. A theorem of Ivanov and Schupp \cite{IS} makes this obstruction transparent: if $U$ is a finitely generated subgroup of infinite index in a free group $A$, there exists a nontrivial normal subgroup $N\lhd A$ with $N\cap U=1$. In an amalgam $A*_U B$ with $B\ne1$, the natural quotient map onto $(A/N)*_U B$ then has nontrivial kernel while remaining injective on $B$, so the amalgam cannot be simple.

In our setting, $S$ is simple and $H$ normally generates $L$, which ensures that any normal subgroup of $\Gamma$ meeting $H$ nontrivially must contain both factors. Meanwhile, the action of $L$ on a product of three trees gives the upper bound on cohomological dimension, and a Gaussian subfield inside the quaternion algebra provides three independent commuting elements.

The main obstacle is showing that the two actions on $T$ induce a faithful action of $\Gamma$; mere agreement on $H$ only defines a homomorphism. To overcome this, we pass to the Bass--Serre tree $Y$ of the amalgam. Each edge stabilizer admits finite quotients at its two endpoints, isomorphic to $\Alt(6)$ on one side and to $\PSL_2(\F_{13})\times\PSL_2(\F_{17})$ on the other. We prove that on the pointwise stabilizer of any geodesic edge path, the values of these two outer reductions can be prescribed independently. This forces edge orbits to grow exponentially along every geodesic in $Y$, whereas any nontrivial kernel on $T$ would produce bounded orbits along an axis in $Y$. Once faithfulness is established, $\Gamma$ sits densely inside the closure of its image in $\Aut(T)$, and the normal subgroup theorem of Creutz and Shalom \cite{CS} yields simplicity.

\section{Preliminaries}\label{sec:prelim}

\subsection{Dimension and amalgams}
A classifying space for a group $G$ is a connected CW complex $K(G,1)$ with fundamental group $G$ and contractible universal cover. A group is \emph{finitely presented} if it admits a presentation with finitely many generators and relators. Any finite classifying space provides such a presentation: after collapsing a maximal tree, the remaining edges yield generators and the attaching maps of the $2$-cells give relators \cite[Section~1.2]{Hatcher}. We denote by $\cd_{\Z}G$ the projective dimension of the trivial $\Z G$-module $\Z$ \cite[Chapters~I and VIII]{Brown}. A $d$-dimensional classifying space yields a free resolution of length $d$ via cellular chains. For any subgroup $U\leq G$, restriction of scalars preserves projectives because $\Z G$ is free over $\Z U$, giving
\[
                     \cd_{\Z}U\leq \cd_{\Z}G.
\]
In particular, $\cd_{\Z}\Z^d=d$, as shown by the cellular resolution of the $d$-torus and its nonvanishing top cohomology. Since a nontrivial finite cyclic group has a periodic resolution and therefore infinite integral cohomological dimension, any group with $\cd_{\Z}G<\infty$ is torsion-free.

We rely on the normal form theorem and the standard description of the Bass--Serre tree from \cite[Chapter~I]{Serre}. For an amalgam $G=A*_U B$ with injective edge maps, both factors embed into $G$. Its Bass--Serre tree has vertex sets $G/A$ and $G/B$, with an edge $gU$ joining $gA$ to $gB$; this action preserves the two vertex types and has no edge inversions. We write $G_e$ and $G_v$ for the stabilizers of an edge $e$ and a vertex $v$. The \emph{star} of $v$ is the set of edges incident to $v$. Assigning each edge length one, we measure the distance between two edges as the distance between their midpoints, so a geodesic edge path $e_0,\ldots,e_n$ satisfies $d(e_0,e_n)=n$.

A subgroup $U$ is \emph{commensurated} in $G$ \cite{CS} if $U\cap gUg^{-1}$ has finite index in both $U$ and $gUg^{-1}$ for every $g\in G$. Equivalently, every $U$-orbit on $G/U$ is finite, since
\[
                 |U\cdot gU|=[U:U\cap gUg^{-1}].
\]
By transitivity and conjugation invariance of commensurability, a subgroup commensurated in both factors of an amalgam is commensurated in the whole amalgam.

\begin{lemma}\label{faithful}
Let $G=A*_U B$ with $U$ commensurated in $G$, and let $\varphi$ be a homomorphism from $G$ that is injective on both $A$ and $B$. If every geodesic $e_0,\ldots,e_n$ in the Bass--Serre tree $Y$ satisfies
\begin{equation}\label{eq:growth}
                         |G_{e_0}\cdot e_n|\ge 2^n,
\end{equation}
then $\varphi$ is injective.
\end{lemma}
\begin{proof}
Since $\ker\varphi$ meets every conjugate of $A$ or $B$ trivially, no nonidentity element $t\in\ker\varphi$ can fix a vertex of $Y$. By the classification of tree automorphisms without inversions \cite[Chapter~I]{Serre}, $t$ translates along an axis with some translation length $\tau>0$. Pick an edge $e$ on this axis. Because $U$ is commensurated in $G$, the subgroup
\[
                    J=G_e\cap t^{-1}G_e t
\]
has finite index in $G_e$. For any $j\in J$, both $j$ and $tjt^{-1}$ lie in $G_e$ and share the same image under $\varphi$; injectivity on $G_e$ therefore gives $tjt^{-1}=j$. Consequently, $J$ fixes $t^m e$ for all $m\ge 1$. On the other hand, \eqref{eq:growth} gives
\[
                   2^{m\tau}\le |G_e\cdot t^m e|\le [G_e:J],
\]
a contradiction since the right-hand side does not depend on $m$.
\end{proof}

\subsection{Closed groups of tree automorphisms}
Fixing a base vertex partitions the vertices of a tree according to the parity of their distance from it; an automorphism is \emph{type-preserving} if it preserves both parts. Equip the automorphism group of a locally finite tree with the topology of pointwise convergence on vertices. Each vertex stabilizer is then compact and open, being the inverse limit of its actions on finite balls. For a closed subgroup $D$, the \emph{local action} at a vertex is the permutation group induced by its stabilizer on the adjacent vertices. We say that $D$ is \emph{locally infinitely transitive} if every vertex stabilizer acts transitively on every sphere centered at that vertex. On a tree, this is equivalent to transitivity on nonbacktracking paths of each fixed length issuing from the vertex \cite[Section~0.2]{BM1}.

\begin{prop}[Burger--Mozes]\label{bm}
Let $D$ be a closed nondiscrete subgroup of the automorphism group of a $6$-regular tree.
\begin{enumerate}
\item[\rm(i)] If $D$ is vertex-transitive with local action $\Alt(6)$ or $\Sym(6)$, then $D$ is locally infinitely transitive.
\item[\rm(ii)] If $D$ is locally infinitely transitive, then the intersection $D^{(\infty)}$ of its open subgroups of finite index is locally infinitely transitive and topologically simple. Moreover, every nontrivial closed normal subgroup of $D$ is cocompact and contains $D^{(\infty)}$.
\end{enumerate}
\end{prop}
\begin{proof}
In (i), both local permutation groups are doubly transitive. For $\Alt(6)$, a point stabilizer is the nonabelian simple group $\Alt(5)$, so \cite[Proposition~3.3.1]{BM1} identifies $D$ with the universal group $U(\Alt(6))$. By the description of vertex stabilizers in \cite[Section~3.2]{BM1}, the action on a sphere of radius $m$ is an iterated wreath product with $\Alt(6)$ on the first layer and $\Alt(5)$ on each subsequent layer. Each of these groups is transitive, yielding transitivity on spheres. For $\Sym(6)$, the point stabilizer $\Sym(5)$ has a transitive nonabelian simple normal subgroup $\Alt(5)$ of index two, so \cite[Proposition~3.3.2]{BM1} applies by vertex transitivity.

For (ii), \cite[Proposition~3.1.2]{BM1} establishes the properties of $D^{(\infty)}$ together with the triviality of the quasi-center of $D$ (the subgroup of elements with open centralizer). Since doubly transitive permutation groups are quasiprimitive—meaning every nontrivial normal subgroup acts transitively—\cite[Proposition~1.2.1]{BM1} gives the statement about closed normal subgroups, as any discrete normal subgroup is contained in the quasi-center.
\end{proof}

Recall that a topological group is \emph{topologically simple} if it has no proper nontrivial closed normal subgroups. In Proposition~\ref{bm}(ii), $D^{(\infty)}$ is nonabelian: the stabilizer of a vertex $x$ is transitive on its six neighbors, and for a neighbor $y$, transitivity on paths of length two from $y$ implies that the joint stabilizer of $x$ and $y$ acts transitively on the remaining five neighbors of $x$, producing a nonabelian local action. Moreover, any two vertices at distance two lie in the same $D$-orbit by transitivity around their common neighbor, so each $D$-orbit contains a full parity class. Since compact groups have finite vertex orbits, $D$ is noncompact. It therefore has no nontrivial compact normal subgroup and—passing to closures—no nontrivial abelian normal subgroup either.

A closed subgroup is \emph{cocompact} if its coset space is compact, and a discrete cocompact subgroup of a locally compact group is a \emph{uniform lattice}. We will apply the following special case of the normal subgroup theorem for commensurators.

\begin{theorem}[Creutz--Shalom {\cite[Theorem~1.1]{CS}}]\label{cs}
Suppose that $D$ is second countable, locally compact, and compactly generated, and is not a compact extension of an abelian group. Let $U\le\Lambda\le D$, where $U$ is discrete and cocompact in $D$ and is commensurated by the dense subgroup $\Lambda$. Assume that $|\Lambda\cap M|<\infty$ whenever $M\lhd D$ is closed and $D/M$ is noncompact. Then $[U:U\cap N]<\infty$ for every infinite normal subgroup $N\lhd\Lambda$.
\end{theorem}

\subsection{Finite quotients and subdirect products}
By a \emph{section} of a finite group we mean a quotient of one of its subgroups. If $N\lhd E$ and a simple group $F$ is a section of $E$, then $F$ must be a section of either $N$ or $E/N$: under any epimorphism $V\to F$ with $V\le E$, the image of $V\cap N$ is either all of $F$ or trivial. Inductively, the same holds across any normal series or finite direct product.

We also recall Goursat's lemma. Given a subgroup $W\le A\times B$ projecting onto both factors, set
\[
 A_0=\{a:(a,1)\in W\},\qquad B_0=\{b:(1,b)\in W\}.
\]
These are normal subgroups of $A$ and $B$, respectively, and sending $aA_0\mapsto bB_0$ for $(a,b)\in W$ gives a well-defined isomorphism $A/A_0\cong B/B_0$. When $A$ and $B$ are profinite and $W$ is closed, both kernels are closed and this isomorphism is a homeomorphism by compactness. Thus any proper closed subdirect product yields a nontrivial common profinite quotient.

\begin{lemma}\label{pairwise}
Let $D=F_1\times\cdots\times F_s$ be a finite direct product of nonabelian simple groups.
\begin{enumerate}
\item[\rm(i)] Every normal subgroup of $D$ is a subproduct of some of the factors $F_i$.
\item[\rm(ii)] Any subgroup of $D$ that projects onto each factor and onto each pair of factors is equal to $D$. In particular, if a proper subgroup projects onto every factor, then on that subgroup some two coordinates are related by an isomorphism.
\end{enumerate}
\end{lemma}
\begin{proof}
Taking commutators with elements supported in the $i$-th coordinate shows that any normal subgroup projecting nontrivially onto $F_i$ intersects $F_i$ nontrivially; simplicity then yields (i). For (ii), we proceed by induction on $s$. Projecting onto the first $s-1$ factors, if the subgroup is proper then Goursat's lemma identifies $F_s$ with a simple quotient of that product. By (i), this quotient must come from a single factor, contradicting surjectivity onto the corresponding pair. The final claim follows by applying Goursat's lemma to any pair on which the projection fails to be surjective.
\end{proof}

\subsection{The local linear groups}
Fix an odd prime $r$ and let $X_r$ be the Bruhat--Tits tree of $\PGL_2(\Q_r)$, with base vertex $o_r=[\Z_r^2]$. Its vertices are homothety classes of full $\Z_r$-lattices in $\Q_r^2$, two classes being adjacent if they admit representatives one contained in the other with index $r$ \cite[Chapter~II]{Serre}. Thus $X_r$ is $(r+1)$-regular. Let $X_r^+$ denote the set of vertices at even distance from $o_r$. By elementary divisors, the parity of the displacement of $o_r$ equals the $r$-adic valuation of the determinant modulo two; more concretely, an integral matrix having a unit entry and determinant of valuation $m$ moves $o_r$ to distance $m$.

For $r=13,17$, set
\[
     P_r=\PSL_2(\Q_r),\qquad K_r=\PSL_2(\Z_r),\qquad
     F_r=\PSL_2(\F_r),
\]
defined as the images of the respective special linear groups in the projective groups. The stabilizer of $o_r$ in $P_r$ is $K_r$, whose action on the neighbors of $o_r$ is given by reduction modulo $r$ to $F_r$ acting on the projective line. More generally, scaling each lattice to have elementary divisors $1,r^m$ identifies the sphere of radius $m\ge 1$ around $o_r$ with the free rank-one summands of $(\Z/r^m\Z)^2$. Since any primitive vector lifts to the first column of a matrix in $\SL_2(\Z_r)$, $K_r$ acts transitively on every sphere, and its action on the ball of radius $m$ factors through reduction modulo $r^m$.

We record two standard algebraic facts about these linear groups. Over any field or local ring, row and column elimination shows that the upper and lower elementary unipotents generate $\SL_2$: any unimodular column contains a unit entry, and the matrices
\[
 w(t)=
 \begin{pmatrix}1&t\\0&1\end{pmatrix}
 \begin{pmatrix}1&0\\-t^{-1}&1\end{pmatrix}
 \begin{pmatrix}1&t\\0&1\end{pmatrix}
 =\begin{pmatrix}0&t\\-t^{-1}&0\end{pmatrix}
\]
provide signed row swaps together with the diagonal matrices $w(t)w(-1)$. Over $\Q_r$, $\Z_r$, or $\F_r$ ($r=13,17$), $3$ and $-3/4$ are units, so these elementary unipotents appear as commutators with $\operatorname{diag}(2,1/2)$; hence $K_r$ is perfect.

Over $\Q_r$ or $\F_r$, the projective group $\PSL_2$ is also simple. Indeed, its action on the projective line is faithful and doubly transitive, so any nontrivial normal subgroup acts transitively. Consequently, the image of a point stabilizer in the quotient must be the entire quotient. Its normal subgroup of translations therefore has an abelian image that is normal in the quotient. Because conjugates of translations generate $\PSL_2$ by elimination, the quotient is abelian, and perfectness forces it to be trivial.

\begin{lemma}\label{lift}
For $r=13,17$, the only closed subgroup of $K_r$ mapping onto $F_r$ is $K_r$ itself. Moreover, the only closed subgroup of $K_{13}\times K_{17}$ projecting onto both factors is the entire product.
\end{lemma}
\begin{proof}
Let $V\le\SL_2(\Z_r)$ be the full preimage of the given closed subgroup; since $\{\pm I\}\le V$, $V$ maps onto $\SL_2(\F_r)$. Set $U=I+E_{12}$ and pick a lift $g=U+rA\in V$. Because $r\ge5$, expanding $g^r$ modulo $r^2$ gives
\[
 g^r\equiv U^r+r\sum_{i=0}^{r-1}U^iAU^{r-1-i}
          \equiv I+rE_{12}\pmod {r^2},
\]
as each entry of the summand modulo $r$ is a polynomial in $i$ of degree at most two, and the power sums of $1,i,i^2$ over $0\le i\le r-1$ vanish modulo $r$.

In the $m$-th congruence kernel $\ker(\SL_2(\Z_r)\to\SL_2(\Z/r^m\Z))$, the map $I+r^m X\mapsto X\bmod r$ is a homomorphism onto the additive group of trace-zero matrices over $\F_r$ whose kernel is the next congruence subgroup. For $m=1$, the image of $V$ contains $E_{12}$ and hence all of its $\SL_2(\F_r)$-conjugates. Conjugating $E_{12}$ by $w(1)$ and $I+E_{21}$ produces $-E_{21}$ and $E_{12}-E_{21}+E_{22}-E_{11}$, respectively, which together with $E_{12}$ span the trace-zero space. For $m\ge1$,
\[
                 (I+r^m X)^r\equiv I+r^{m+1}X\pmod{r^{m+2}},
\]
so $V$ covers every congruence quotient inductively. Starting with a lift modulo $r$ and adjusting layer by layer approximates every matrix in $\SL_2(\Z_r)$ by elements of $V$, and closedness gives $V=\SL_2(\Z_r)$.

By the same congruence filtration, the kernel of $K_r\to F_r$ is pro-$r$. Under any continuous epimorphism from $K_r$ onto a finite simple group, the image of this pro-$r$ kernel is either trivial or the whole quotient; the latter would yield a simple group of order $r$, contradicting perfectness of $K_r$. Thus $F_r$ is the unique finite simple quotient of $K_r$. Since $|F_r|=r(r^2-1)/2$, we have
\[
           |F_{13}|=1092,\qquad |F_{17}|=2448,
\]
so $K_{13}$ and $K_{17}$ share no nontrivial profinite quotient (as any such quotient would admit a finite simple quotient). Goursat's lemma completes the proof.
\end{proof}

\section{A simple amalgam of cohomological dimension three}\label{sec:main}

\subsection{The simple vertex group}
Let $T_a$ and $T=T_b$ be $6$-regular trees with base vertices $o_a$ and $o_b$. We take the group $R$ constructed by Radu \cite[Corollary~IV(i)]{Radu}, which acts simply transitively on the vertices of $T_a\times T$. Because the matching of generators between the two vertex groups will be crucial, we record its presentation explicitly: $R$ is generated by $a_1,a_2,a_3,b_1,b_2,b_3$, where we write $a_{-i}=a_i^{-1}$ and $b_{-i}=b_i^{-1}$, subject to the relators $a_i b_j a_k b_l$ for the ten quadruples $(i,j,k,l)$ listed in
\[
\begin{array}{ccccc}
(1,1,-2,1)&(1,2,2,-2)&(1,-2,-2,-1)&(1,-1,-2,2)&(1,3,1,-3)\\
(2,3,2,3)&(2,-3,3,-3)&(3,1,-3,-1)&(3,2,3,3)&(3,-2,3,-2).
\end{array}
\]
At the basepoint $(o_a,o_b)$, the six signed $a$-letters carry the basepoint to its neighbors in $T_a$, while the six signed $b$-letters carry it to its neighbors in $T$.

Recording the parities of total $a$-exponent and $b$-exponent defines an epimorphism $R\to C_2\times C_2$; let $S$ be its kernel. Radu's corollary furnishes a simple subgroup of index four in $R$. Being infinite, this simple subgroup maps trivially to $C_2\times C_2$, and comparing indices shows that it coincides with $S$. Note that $S$ preserves the bipartition of each tree, and its orbit through $(o_a,o_b)$ consists of all pairs of even vertices.

The subgroup $\langle b_1,b_2,b_3\rangle$ acts simply transitively on the vertices of the fiber $\{o_a\}\times T$: the orbit map from the Cayley tree of the free group on $\{b_1,b_2,b_3\}$ to $T$ is a bijection on edges at every vertex and is therefore a tree isomorphism. Simple transitivity of $R$ on $T_a\times T$ then implies that $\langle b_1,b_2,b_3\rangle$ is the entire stabilizer $R_{o_a}$. Consequently,
\begin{equation}\label{eq:H}
 H=S_{o_a}=\{w\in\langle b_1,b_2,b_3\rangle: |w|\equiv0\pmod2\}
\end{equation}
acts freely on $T$ with two vertex orbits. Its quotient graph has two vertices joined by six edges, so $H$ is a free group of rank $6-2+1=5$. Interchanging the $a$- and $b$-letters gives the corresponding description of $S_{o_b}$.

\begin{lemma}\label{simplelocal}
The projections of $S$ to $\Aut(T_a)$ and $\Aut(T)$ are faithful, and their closures are nondiscrete and locally infinitely transitive. Moreover, the action of $H$ on the neighbors of $o_a$ in $T_a$ has image $\Alt(6)$.
\end{lemma}
\begin{proof}
Order the six directions at each base vertex as $(1,-1,2,-2,3,-3)$, indexed from $1$ to $6$. Let $p_i$ denote the permutation induced by $a_i$ on the neighbors of $o_b$ in $T$, and let $q_i$ denote the permutation induced by $b_i$ on the neighbors of $o_a$ in $T_a$. Acting on the right (so the rightmost permutation is applied first), their one-line forms are
\begin{equation}\label{eq:perms}
\begin{array}{c|ccc}
i&1&2&3\\ \hline
p_i&243156&312465&126345\\
q_i&341256&342165&214563 .
\end{array}
\end{equation}
Indeed, rewriting a relator as $a_i b_j=b_{-l}a_{-k}$ gives $p_i(j)=-l$ in signed directions; cyclic shifts by two letters, inverse relators, and the analogous one-letter shifts for $b_i$ determine the remaining entries.

We check directly what these permutations generate. Here $p_1=(1\,2\,4)$, while $p_3$ fixes $1,2$ and cycles $3,4,5,6$. Conjugating $p_1$ by powers of $p_3$ therefore yields all $3$-cycles $(1\,2\,j)$ ($3\le j\le6$), which generate $\Alt(6)$: for $j\ne k$, conjugating $(1\,2\,k)$ by $(1\,2\,j)^{-1}$ gives $(j\,1\,k)$, and $(i\,j\,k)=(1\,i\,j)(1\,j\,k)$ for distinct $1,i,j,k$. Since $p_3$ is odd, $\langle p_1,p_2,p_3\rangle=\Sym(6)$. For the second row, each $q_i$ is even, and
\[
            q_1q_3q_2=(1\,2\,5),\qquad q_3=(1\,2)(3\,4\,5\,6).
\]
Conjugating this $3$-cycle by powers of $q_3$ again yields the same generating $3$-cycles up to inversion, so $\langle q_1,q_2,q_3\rangle=\Alt(6)$. In both rows, the image of words of even length has index at most two in the generated group and thus contains $\Alt(6)$; in the first row it also contains the odd permutation $p_1p_3$, so it equals $\Sym(6)$.

Each projection of $S$ is nontrivial and therefore faithful by simplicity of $S$. By \eqref{eq:H} and its counterpart for $S_{o_b}$, each projection intersects a compact vertex stabilizer in an infinite subgroup and is thus nondiscrete. For either tree, let $D$ be the closure of the projection of $R$. Then $D$ is vertex-transitive, and because vertex stabilizers are open and neighbor sets are finite, its local action is the corresponding row group in \eqref{eq:perms}. Proposition~\ref{bm}(i) therefore shows that $D$ is locally infinitely transitive.

Finally, the closure of the projection of $S$ is a closed subgroup of finite index in $D$; hence it is open and contains $D^{(\infty)}$. Conversely, the action of $D$ on the cosets of any open subgroup of finite index is trivial on $S$ (since $S$ is infinite simple) and therefore on its closure. Thus the closure equals $D^{(\infty)}$, and Proposition~\ref{bm}(ii) completes the proof.
\end{proof}

\subsection{The arithmetic vertex group}
Next, we review the quaternionic lattice construction of Rungtanapirom, Stix, and Vdovina \cite[Section~3]{RSV} for the primes $5,13,17$, recording the explicit elements needed to identify the amalgamated subgroup. In the rational Hamilton quaternion algebra, write $(a,b,c,d)$ for $a+b\si+c\sj+d\sk$, where $\si^2=\sj^2=-1$ and $\si\sj=\sk=-\sj\si$, with reduced norm
\[
          N(q)=q\bar q=a^2+b^2+c^2+d^2.
\]
Projective classes are taken modulo $\Q^\times$. For each $r\in\{5,13,17\}$, since $r\equiv1\pmod4$, we may pick $u_r\in\Z_r$ with $u_r^2=-1$ and consider the splitting
\begin{equation}\label{eq:matrix}
      (a,b,c,d)\longmapsto
      \begin{pmatrix}
        a+u_rb&c+u_rd\\
        -c+u_rd&a-u_rb
      \end{pmatrix}.
\end{equation}
This map has determinant $N(q)$, and because $2u_r$ is a unit in $\Z_r$, it identifies the order of quaternions with $\Z_r$-coordinates with $M_2(\Z_r)$. Passing to projective classes gives an injective homomorphism from rational projective quaternions into $\PGL_2(\Q_r)$, since a scalar matrix in \eqref{eq:matrix} forces $b=c=d=0$.

Let $W_r$ be the set of integral quaternions of norm $r$ whose scalar part is positive and odd and whose remaining three coordinates are even, and let $L_0$ be the group generated by the projective classes of $W_5\cup W_{13}\cup W_{17}$. Up to fixing signs by positivity of the scalar coordinate, these are the generating sets in \cite[Section~3]{RSV} for $r\equiv1\pmod4$. Permuting and changing signs among the last three coordinates produces all elements of $W_r$ from the patterns below:
\[
\begin{array}{ccl}
\toprule
 r& |W_r|&\text{patterns}\\
\midrule
5&6&(1,2,0,0)\\
13&14&(1,2,2,2),\ (3,2,0,0)\\
17&18&(1,4,0,0),\ (3,2,2,0)\\
\bottomrule
\end{array}
\]
Note that quaternion conjugation preserves each $W_r$ and represents inversion in $L_0$.

\begin{lemma}\label{regular}
The group $L_0$ acts simply transitively on the vertices of $X_5\times X_{13}\times X_{17}$, and its type-preserving subgroup $L$ has index eight. Moreover, the stabilizer of $(o_{13},o_{17})$ in $L$ is identified with $H$ by restricting the assignment
\begin{equation}\label{eq:mark}
       b_1\longmapsto x=1+2\si,\qquad
       b_2\longmapsto y=1+2\sj,\qquad
       b_3\longmapsto z=1+2\sk
\end{equation}
to words of even length, and under this identification there is an $H$-equivariant isomorphism $T\cong X_5$.
\end{lemma}
\begin{proof}
Each element of $W_r$ moves $o_r$ to an adjacent vertex in $X_r$ while fixing the other two base vertices. If $s,t\in W_r$ send $o_r$ to the same neighbor, then $t^{-1}s=\bar t s/r$ fixes $o_r$ and has determinant one; its image under \eqref{eq:matrix} therefore lies in $\GL_2(\Z_r)$, so $\bar t s/r$ has $r$-adic integral coordinates and hence integral coordinates everywhere. Since it has norm one and is congruent to $1$ modulo $2$, it must be $\pm1$, and positivity forces $s=t$. As $|W_r|=r+1$, the $L_0$-orbit of $(o_5,o_{13},o_{17})$ contains all neighbors in every coordinate and therefore equals the whole vertex set by translation and connectedness.

To verify freeness, represent any word in the generators as a product in $W_5\cup W_{13}\cup W_{17}$ (using conjugates for inverses) and divide by the greatest common divisor of its four coordinates. This divisor is odd, so the resulting primitive quaternion $q$ remains congruent to $1$ modulo $2$, and every prime factor of $N(q)$ lies in $\{5,13,17\}$. If $q$ fixes $(o_5,o_{13},o_{17})$, its matrix under \eqref{eq:matrix} at each $r\in\{5,13,17\}$ is a scalar multiple of a matrix in $\GL_2(\Z_r)$. Primitivity of $q$ and \eqref{eq:matrix} imply that this scalar is a unit in $\Z_r$, so $N(q)=1$ and the projective class of $q$ is trivial.

Each generator changes the distance parity in its own coordinate while leaving the other two unchanged, so $L$ has index eight and acts transitively on triples of even vertices. In the $5$-fiber, the six classes in $W_5$ are $x,y,z$ and their inverses; as in \eqref{eq:H}, their Cayley tree maps isomorphically onto $X_5$. Simple transitivity of $L_0$ identifies this free group with the stabilizer of $(o_{13},o_{17})$ in $L_0$, and intersecting with $L$ singles out the words of even length. Matching the two marked Cayley trees yields the desired $H$-equivariant isomorphism $T\cong X_5$.
\end{proof}

Henceforth we identify the two copies of $H$ and the two trees $T$ and $X_5$ via Lemma~\ref{regular}. Because the valuations of the reduced norm at $5,13,17$ are even for every element of $L$, each element of $L$ has square norm modulo $(\Q^\times)^2$, so its projection to the last two factors lands in $P=P_{13}\times P_{17}$. Denote this projection by $\pi:L\to P$ and set $K=K_{13}\times K_{17}$. Then
\begin{equation}\label{eq:preimage}
       H=\pi^{-1}(K),\qquad L/H\ \cong\ X_{13}^+\times X_{17}^+
\end{equation}
as a stabilizer identity and an isomorphism of $L$-sets, respectively.

\begin{lemma}\label{dense}
The image $\pi(H)$ is dense in $K$, and $\pi(L)$ is dense in $P$. Furthermore, the normal closure of $H$ in $L$ is all of $L$.
\end{lemma}
\begin{proof}
We first verify that even-length words in $x,y,z$ map onto both $F_{13}$ and $F_{17}$. Choosing the square roots $u_r$ in \eqref{eq:matrix} with the residues listed below, we obtain the following representatives of projective classes:
\[
\begin{array}{ccccc}
\toprule
r& u_r\bmod r & x^2\bmod r & w & w\bmod r\\
\midrule
13&5&\operatorname{diag}(4,3)&x^4y^2&
 \left(\begin{smallmatrix}4&12\\3&12\end{smallmatrix}\right)\\[3pt]
17&4&\operatorname{diag}(13,15)&x^2y^2&
 \left(\begin{smallmatrix}12&1\\8&6\end{smallmatrix}\right)\\
\bottomrule
\end{array}
\]
In each row, $w$ reduces to a nontrivial projective unipotent: its characteristic polynomial has discriminant zero while both off-diagonal entries are nonzero. Hence its unique fixed point on $\mathbb{P}^1(\F_r)$ is neither $[1:0]$ nor $[0:1]$ and is therefore moved by $x^2$. Changing coordinates to the two distinct fixed points of $w$ and $x^2wx^{-2}$, these two elements generate full upper and lower unipotent subgroups over the prime field $\F_r$, which together generate $F_r$.

Since $\overline{\pi(H)}$ is compact, its projections to $K_{13}$ and $K_{17}$ are closed. Applying Lemma~\ref{lift} first to each factor and then to the product gives $\overline{\pi(H)}=K$. Because $L$ acts transitively on $X_{13}^+\times X_{17}^+$, every left coset of $K$ in $P$ meets $\pi(L)$, whence $\overline{\pi(L)}=P$.

Now let $M$ be the normal closure of $H$ in $L$. By density of $\pi(L)$, $\overline{\pi(M)}$ is a normal subgroup of $P$ containing $K$. In particular, its intersection with each simple factor $P_r$ contains the nontrivial subgroup $K_r$, so simplicity of $P_{13}$ and $P_{17}$ forces $\overline{\pi(M)}=P$. For any $\ell\in L$, the open set $\pi(\ell)K$ therefore intersects $\pi(M)$. Using \eqref{eq:preimage}, this yields $M\cap \ell H\ne\varnothing$, and since $H\le M$, we conclude that $\ell\in M$.
\end{proof}

\subsection{Finite actions of edge stabilizers}\label{sec:edge}
Form the amalgam $\Gamma=S*_H L$ via \eqref{eq:mark}, and let $Y$ be its Bass--Serre tree. Denote by $e_*$ the base edge $H$ joining the vertices $S$ and $L$. The stars of its endpoints identify with
\[
              S/H\cong T_a^+,\qquad
              L/H\cong X_{13}^+\times X_{17}^+ ,
\]
where $T_a^+$ is the set of vertices of $T_a$ at even distance from $o_a$. Every vertex of $Y$ thus has infinite valence. Moreover, $H$-orbits on both stars are finite because $H$ fixes the marked point and the auxiliary trees are locally finite; hence $H$ is commensurated in $\Gamma$.

Given any incident vertex--edge pair $(v,e)$ in $Y$, pick an element of $\Gamma$ sending it to the base incidence of the same type (choosing the identity at the base). Conjugating by this element identifies $\Gamma_e$ with $H$, and in the star of $v$ the edge $e$ corresponds to a marked point. Although the star consists only of even vertices or pairs thereof, $\Gamma_e$ acts on the full auxiliary trees. For each $m\ge1$, let
\[
             \sigma_{v,e,m}:\Gamma_e\longrightarrow K_{v,e,m}
\]
denote the restriction of this action to the ball of radius $m$ around the marked point (or the product of the two coordinate balls of radius $m$), viewed as a surjection onto its image $K_{v,e,m}$. Write $\rho_{v,e}:\Gamma_e\to D_v$ for the induced action on the first sphere. These objects are summarized below:
\begin{equation}\label{eq:types}
\begin{array}{cccc}
\toprule
\text{type of }v&\text{auxiliary trees}&\text{marked point}&D_v\\
\midrule
 S&T_a&o_a&\Alt(6)\\
 L&X_{13},X_{17}&(o_{13},o_{17})&F_{13}\times F_{17}\\
\bottomrule
\end{array}
\end{equation}
Surjectivity of $\rho_{v,e}$ follows from Lemmas~\ref{simplelocal} and~\ref{dense}. The transporting element in $\Gamma$ is unique up to right multiplication by $H$, which conjugates the finite actions by the image of an element of $H$. Consequently, $\ker\sigma_{v,e,m}$ and $\ker\rho_{v,e}$ depend only on $(v,e)$, and conjugation in $\Gamma$ carries each of the three simple coordinate projections to a coordinate of the same type.

Two basic properties will be used repeatedly. First, any finite collection of edges incident to $v$ has representing points inside the balls of radius $m$ for sufficiently large $m$, so $\ker\sigma_{v,e,m}$ fixes them all. Second, any subgroup of $\Gamma_e$ mapping onto $D_v$ can move any prescribed edge $f\ne e$ at $v$: picking a coordinate in which the representing points for $e$ and $f$ differ, the first-layer action is transitive on directions and can therefore move the initial edge of the geodesic from the marked point to the point representing $f$.

We refer to $\Alt(6)$ as the simple factor of type $S$, and to $F_{13}$ and $F_{17}$ as the simple factors of type $L$; these three groups are pairwise nonisomorphic. For all $m\ge1$, the following structural restrictions hold:
\begin{enumerate}
\item[\rm(i)] $K_{v,e,m}$ has no section isomorphic to a simple factor of the opposite type.
\item[\rm(ii)] $\ker(K_{v,e,m}\to D_v)$ has no section isomorphic to any of the three simple factors.
\end{enumerate}
Indeed, for type $S$, each layer beyond the first sphere embeds into a finite direct product of copies of $\Sym(5)$ via the action on the five outward neighbors of each vertex. By order considerations, none of $\Alt(6)$, $F_{13}$, or $F_{17}$ is a section of $\Sym(5)$, so the observation on sections from Section~\ref{sec:prelim} rules out both (i) and (ii). For type $L$, neither $|F_{13}|=1092$ nor $|F_{17}|=2448$ is divisible by $5$, while the congruence description of the ball actions shows that $\ker(K_{v,e,m}\to D_v)$ embeds into the product of a finite $13$-group and a finite $17$-group. Again both restrictions follow.

\begin{lemma}\label{remove}
Let $M\le\Gamma_e$ and let $A:M\to D$ be an epimorphism onto a finite direct product of the three simple groups in \eqref{eq:types}, allowing repetitions. Assume that either
\begin{enumerate}
\item[\rm(a)] $(A,\rho_{v,e})(M)=D\times D_v$, or
\item[\rm(b)] every factor of $D$ has type opposite to $v$.
\end{enumerate}
Then for every $m\ge1$,
\[
                     A(M\cap\ker\sigma_{v,e,m})=D .
\]
In particular, one can prescribe the value of $A$ while fixing any given finite set of edges incident to $v$.
\end{lemma}
\begin{proof}
Write $\sigma=\sigma_{v,e,m}$, and set $J=M\cap\ker\rho_{v,e}$ in case (a) and $J=M$ in case (b). In both cases $A(J)=D$. Since $\ker\sigma\le\ker\rho_{v,e}$, $A$ descends to an epimorphism
\[
               \sigma(J)\longrightarrow D/A(M\cap\ker\sigma).
\]
If the target were nontrivial, Lemma~\ref{pairwise}(i) would provide a simple quotient isomorphic to one of the factors of $D$, violating restriction (ii) in case (a) and restriction (i) in case (b).
\end{proof}

\subsection{Independence for adjacent edges}\label{sec:two}
Given a geodesic edge path in $Y$, we call the reductions at its two endpoints (along the terminal path edges) its \emph{outer reductions}. All stabilizers of edge paths below are taken pointwise.

\begin{lemma}\label{two}
Let $e$ and $f$ be distinct edges incident to $v$, with opposite endpoints $u$ and $w$, respectively. Then
\[
                (\rho_{u,e},\rho_{w,f})(\Gamma_e\cap\Gamma_f)
                         =D_u\times D_w .
\]
\end{lemma}
\begin{proof}
Fix a simple factor $F$ of type opposite to $v$. For each edge $a$ incident to $v$, denote by $\alpha_a:\Gamma_a\to F$ the corresponding coordinate reduction at its opposite endpoint. By Lemma~\ref{remove}(b), each $\alpha_a$ remains surjective on the joint stabilizer of any finite family of edges at $v$ containing $a$. Similarly, if $(\alpha_a,\alpha_b)$ maps $\Gamma_a\cap\Gamma_b$ onto $F^2$, applying Lemma~\ref{remove}(b) with $D=F^2$ shows that it remains surjective after intersecting with the stabilizers of finitely many further edges at $v$.

Write $a\sim b$ if $\alpha_a$ and $\alpha_b$ have the same kernel on $\Gamma_a\cap\Gamma_b$. By Goursat's lemma, this holds if and only if $\alpha_a$ and $\alpha_b$ agree on $\Gamma_a\cap\Gamma_b$ up to a unique automorphism of $F$; otherwise their joint image is all of $F^2$. Both properties persist upon passing to any further finite intersection of edge stabilizers at $v$. In particular, if $a\sim b$ and $b\sim c$, composing the two identifying automorphisms on $\Gamma_a\cap\Gamma_b\cap\Gamma_c$ rules out surjectivity of $(\alpha_a,\alpha_c)$ onto $F^2$ there, and hence on $\Gamma_a\cap\Gamma_c$. Thus $\sim$ is a $\Gamma_v$-invariant equivalence relation on the star of $v$, and the identifying automorphisms are compatible on triples.

\smallskip
\noindent\emph{The vertex of type $S$.}
After conjugation we may assume $v=S$. We first observe that $S$ acts primitively on $T_a^+$. Indeed, by Lemma~\ref{simplelocal}, the stabilizer of an even vertex in the closure of the projection of $S$ is open and acts transitively on every sphere centered at that vertex; since the stabilizer in $S$ is dense in it and spheres are finite, the stabilizer in $S$ is also transitive on every sphere. If two distinct vertices at distance $2m$ lie in the same class of an $S$-invariant equivalence relation, the entire sphere of radius $2m$ around the first belongs to that class. Branching at their common predecessor yields two vertices in this sphere at distance two, so transitivity on ordered pairs at distance two and connectedness by steps of length two force the equivalence relation to be universal.

Suppose for contradiction that $\sim$ is universal. Composing each $\alpha_a$ with a suitable automorphism of $F$, we may arrange that $\alpha_a$ agrees with $\alpha_{e_*}$ on $\Gamma_a\cap\Gamma_{e_*}$; triple compatibility then guarantees agreement on every pairwise intersection $\Gamma_a\cap\Gamma_b$. For each $s\in S$, define
\[
      \theta_s(\alpha_a(h))=\alpha_{sa}(shs^{-1})
                           \qquad(h\in\Gamma_a).
\]
For a fixed edge $a$, transport of kernels shows that $\theta_s\in\Aut(F)$. Comparing values on $\Gamma_a\cap\Gamma_b$ (where both adjusted maps coincide and are surjective) shows that $\theta_s$ does not depend on $a$. Thus $s\mapsto\theta_s$ is a homomorphism $S\to\Aut(F)$. Setting $a=e_*$, we see that the image of $H$ contains all inner automorphisms of $F$, contradicting the fact that $S$ has no nontrivial finite quotients.

\smallskip
\noindent\emph{The vertex of type $L$.}
Now suppose $v=L$, so that $F=\Alt(6)$. If two distinct pairs of even vertices in $X_{13}^+\times X_{17}^+$ are equivalent, pick a coordinate $r\in\{13,17\}$ in which they differ. By Lemma~\ref{dense} and spherical transitivity of $K_{13}$ and $K_{17}$, the stabilizer of the first pair acts transitively on the product of the two spheres passing through the second pair. Choosing two pairs in this product that agree in the other coordinate and lie at distance two in coordinate $r$, we obtain two equivalent pairs at distance two in coordinate $r$. Transitivity on pairs with these distances, followed by steps of length two, implies that altering only the $r$-coordinate always preserves the equivalence class.

We rule out both $r=13$ and $r=17$ by explicit elements. In the words below, capital letters denote the projective inverses of $x,y,z$ from \eqref{eq:mark}, represented by their quaternion conjugates. Set
\[
 \ell_{13}=(1,-2,-2,-2)^2=(-11,-4,-4,-4),\qquad
 \ell_{17}=(1,-4,0,0)(1,0,-4,0)=(1,-4,-4,16).
\]
Each factor of $\ell_r$ lies in $W_r$; since $\ell_r$ has norm $r^2$ and is primitive at $r$, it moves $o_r$ to distance two while fixing the other marked basepoint. The even-length words in the table satisfy $h\ell_r=\ell_r h'$:
\begin{equation}\label{eq:obstruction}
\begin{array}{ccccc}
\toprule
r & h & h' & \alpha_{e_*}(h) & \alpha_{e_*}(h')\\
\midrule
13 &\mathtt{xxxZyz}&\mathtt{yXyXYx}& (2\,6\,3\,4\,5)&(3\,4)(5\,6)\\
17 &\mathtt{xxZXyy}&\mathtt{zyZZyx}& (1\,3)(2\,6\,5\,4)&(1\,5\,2\,4\,6)\\
\bottomrule
\end{array}
\end{equation}
This can be checked directly: the permutations are products of the $q_i$ from \eqref{eq:perms}, and quaternion multiplication gives
\[
\begin{array}{c|ccc}
 r&h&h'&h\ell_r=\ell_r h'\\ \hline
 13&(-39,-98,66,12)&(-39,-18,82,-84)&(349,1018,-1010,680)\\
 17&(1,-118,32,-26)&(1,122,-16,22)&(73,286,2020,590).
\end{array}
\]
Consequently, $h$ fixes both $e_*$ and $\ell_r e_*$, and by conjugation its outer reduction at $\ell_r e_*$ has the same order as $\alpha_{e_*}(h')$. In \eqref{eq:obstruction}, the orders of $\alpha_{e_*}(h)$ and $\alpha_{e_*}(h')$ are $5$ and $2$ for $r=13$, and $4$ and $5$ for $r=17$. Because an automorphism cannot change element orders, we have $e_*\not\sim\ell_r e_*$ for both primes, a contradiction.

Thus $(\alpha_e,\alpha_f)$ maps $\Gamma_e\cap\Gamma_f$ onto $F^2$ for every matching pair of simple coordinates. Pairs of nonisomorphic coordinates have full joint image by Goursat's lemma, and the coordinates at either individual endpoint map jointly onto $D_u$ or $D_w$ by Lemma~\ref{remove}(b). Applying Lemma~\ref{pairwise}(ii) finishes the proof.
\end{proof}

\subsection{The two ends of a geodesic}
For a geodesic edge path in $Y$ with edges $e_i=[v_i,v_{i+1}]$ ($0\le i\le n$), write
\[
                 \dc{i}{j}=\bigcap_{s=i}^j\Gamma_{e_s}
                 \qquad (0\le i\le j\le n).
\]
We now extend independence from adjacent edges to geodesic segments of arbitrary length.

\begin{prop}\label{path}
For any geodesic edge path $e_0,\ldots,e_n$ in $Y$, the pointwise stabilizer maps onto the product of the outer quotients:
\[
       (\rho_{v_0,e_0},\rho_{v_{n+1},e_n})(\dc{0}{n})
                   =D_{v_0}\times D_{v_{n+1}}.
\]
\end{prop}
\begin{proof}
We argue by induction on $n$. For $n=0$, the simple factors at $v_0$ and $v_1$ are pairwise nonisomorphic, so the claim follows from Goursat's lemma and Lemma~\ref{pairwise}. The case $n=1$ is Lemma~\ref{two}. Fix $n\ge2$ and assume the statement holds for all shorter segments.

By the induction hypothesis, the outer reductions of $\dc{0}{n-1}$ at $v_0$ and $v_n$ map jointly onto $D_{v_0}\times D_{v_n}$. Applying Lemma~\ref{remove}(a) at $(v_n,e_{n-1})$ with $A=\rho_{v_0,e_0}|_{\dc{0}{n-1}}$ and choosing $m$ large enough that $\ker\sigma_{v_n,e_{n-1},m}$ fixes $e_n$, we see that $\rho_{v_0,e_0}$ remains surjective on $\dc{0}{n}$. Reversing the path gives surjectivity of $\rho_{v_{n+1},e_n}$ on $\dc{0}{n}$ as well.

Suppose for contradiction that the joint image is proper. By Lemma~\ref{pairwise}(ii), there exist a simple factor $F$ common to both endpoints and coordinate projections
\[
          \alpha:\Gamma_{e_0}\longrightarrow F,\qquad
          \beta:\Gamma_{e_n}\longrightarrow F
\]
such that $\beta=\eta\circ\alpha$ on $\dc{0}{n}$ for some $\eta\in\Aut(F)$. Since $\dc{0}{n-1}$ maps onto $D_{v_n}$, we can pick an element $g\in\dc{0}{n-1}$ sending $e_n$ to an edge $e'_n\ne e_n$; note that $e'_n\ne e_{n-1}$ because $g$ fixes $e_{n-1}$. Let $\beta'$ denote the transported terminal coordinate at the far end of $e'_n$. Conjugating the relation $\beta=\eta\circ\alpha$ by $g$ yields $\beta'=\eta'\circ\alpha$ on $\dc{0}{n-1}\cap\Gamma_{e'_n}$ for some $\eta'\in\Aut(F)$, as $g$ fixes $(v_0,e_0)$.

For each $0\le k\le n$, define
\[
                    M_k=\dc{k}{n}\cap\Gamma_{e'_n}.
\]
On $M_0$, both $\beta$ and $\beta'$ are determined by $\alpha$, so $(\beta,\beta')(M_0)$ has cardinality at most $|F|$. We will reach a contradiction by proving via descending induction that
\begin{equation}\label{eq:fork}
                       (\beta,\beta')(M_k)=F^2
                       \qquad(0\le k\le n).
\end{equation}
For $k=n$, \eqref{eq:fork} is Lemma~\ref{two} applied to $e_n$ and $e'_n$. Since $F$ has type opposite to $v_n$, Lemma~\ref{remove}(b) at $(v_n,e_n)$ allows us to fix $e_{n-1}$ while keeping the image $F^2$, establishing \eqref{eq:fork} for $k=n-1$.

Now let $1\le k\le n-1$ and assume \eqref{eq:fork} holds for $k$. Set $B_k=\rho_{v_k,e_k}$ and
\[
 P=\dc{k}{n-1},\qquad
 P_1=P\cap\Gamma_{e_n},\qquad P_2=P\cap\Gamma_{e'_n}.
\]
Choose $m$ large enough that the kernel of $\sigma=\sigma_{v_n,e_{n-1},m}$ fixes both $e_n$ and $e'_n$. Then
\begin{equation}\label{eq:J}
         J=P\cap\ker\sigma=P_1\cap\ker\sigma=P_2\cap\ker\sigma
                       \ \le\ M_k=P_1\cap P_2 ,
\end{equation}
and in particular $J$ is normal in both $P_1$ and $P_2$.

Applying the induction hypothesis on segment length to $P$ gives $(B_k,\rho_{v_n,e_{n-1}})(P)=D_{v_k}\times D_{v_n}$, so Lemma~\ref{remove}(a) yields $B_k(J)=D_{v_k}$. Because $k\ge1$, the segments underlying $P_1$ and $P_2$ both have length $n-k<n$; thus the length induction hypothesis also gives
\[
         (B_k,\beta)(P_1)=D_{v_k}\times F,\qquad
         (B_k,\beta')(P_2)=D_{v_k}\times F .
\]
Applying Lemma~\ref{remove}(b) to $\beta$ on $P_1$ and to $\beta'$ on $P_2$ at $(v_n,e_{n-1})$ and using \eqref{eq:J}, we obtain $\beta(J)=\beta'(J)=F$. Hence $(B_k,\beta)(J)$ and $(B_k,\beta')(J)$ are normal subgroups of $D_{v_k}\times F$ projecting onto both factors, so Lemma~\ref{pairwise}(i) implies that both equal $D_{v_k}\times F$.

It follows that on $M_k$, every simple coordinate of $B_k$ is independent of both $\beta$ and $\beta'$. Combined with the descending induction hypothesis $(\beta,\beta')(M_k)=F^2$, Lemma~\ref{pairwise}(ii) gives
\[
                  (B_k,\beta,\beta')(M_k)=D_{v_k}\times F^2 .
\]
Finally, applying Lemma~\ref{remove}(a) at $(v_k,e_k)$ with $A=(\beta,\beta')$ shows that we can fix $e_{k-1}$ while preserving the full image $F^2$, which proves \eqref{eq:fork} for $k-1$. Taking $k=0$ contradicts $|(\beta,\beta')(M_0)|\le|F|$, completing the proof.
\end{proof}

\begin{cor}\label{growth}
For every geodesic $e_0,\ldots,e_n$ in $Y$, we have $|\Gamma_{e_0}\cdot e_n|\ge 2^n$.
\end{cor}
\begin{proof}
For each $1\le i\le n$, Proposition~\ref{path} implies that $\dc{0}{i-1}$ maps onto $D_{v_i}$ and can therefore move $e_i$, so $[\dc{0}{i-1}:\dc{0}{i}]\ge2$. Since an automorphism without inversions that fixes $e_0$ and $e_n$ fixes the entire geodesic between them, we obtain
\[
         |\Gamma_{e_0}\cdot e_n|
              =[\Gamma_{e_0}:\dc{0}{n}]
              =\prod_{i=1}^n [\dc{0}{i-1}:\dc{0}{i}]\ge 2^n .\qedhere
\]
\end{proof}

\subsection{Simplicity and cohomological dimension}

\begin{proof}[Proof of Theorem~\ref{main}]
\emph{Faithfulness.}
By Lemma~\ref{regular}, the actions of $S$ and $L$ on $T$ agree on $H$ and hence induce a homomorphism
\[
                      \varphi:\Gamma\longrightarrow\Aut(T).
\]
Its restriction to $S$ is faithful by Lemma~\ref{simplelocal}. Its restriction to $L$ is also faithful: by \eqref{eq:matrix}, $L$ injects into $\PGL_2(\Q_5)$, and any element of $\PGL_2(\Q_5)$ fixing every vertex of $X_5$ fixes the boundary $\mathbb P^1(\Q_5)$ pointwise \cite[Chapter~II]{Serre} and is therefore trivial. Since $H$ is commensurated in $\Gamma$, Corollary~\ref{growth} and Lemma~\ref{faithful} imply that $\varphi$ is injective.

\smallskip
\noindent\emph{The ambient group.}
Identify $\Gamma$ with its image in $\Aut(T)$ and let $B=\overline{\Gamma}$. Because $T$ is countable and locally finite, $B$ is second countable and locally compact. Both $S$ and $L$ have finite index in finitely generated groups, so $\Gamma$ is finitely generated; together with a compact open vertex stabilizer in $B$, a finite generating set of $\Gamma$ generates an open—hence closed—dense subgroup of $B$, so $B$ is compactly generated.

By Lemma~\ref{simplelocal}, the closure of $S$ in $\Aut(T)$ is nondiscrete and locally infinitely transitive, and both properties are inherited by $B$. Proposition~\ref{bm}(ii) and the discussion following it then show that $B$ is noncompact, contains no nontrivial compact or abelian normal subgroup, and has the property that every nontrivial closed normal subgroup of $B$ is cocompact. In particular, $B$ is not a compact extension of an abelian group.

Because $H$ acts freely on the vertices of $T$, we have $H\cap B_{o_b}=1$, so $H$ is discrete in $B$. Both $S$ and $L$ preserve the bipartition of $T$, hence so does $B$; since $H$ acts transitively on the even vertices of $T$, we have $B=H B_{o_b}$, and compactness of $B_{o_b}$ shows that $H$ is cocompact in $B$. Thus the triple $H\le\Gamma\le B$ satisfies all hypotheses of Theorem~\ref{cs}.

\smallskip
\noindent\emph{Abstract simplicity.}
Let $N\lhd\Gamma$ be an infinite normal subgroup. Theorem~\ref{cs} yields $[H:H\cap N]<\infty$. Since $H$ is infinite, $N\cap S$ is nontrivial, and simplicity of $S$ forces $S\le N$. Hence $H\le N$, and Lemma~\ref{dense} then gives $L\le N$. Therefore $N=\Gamma$, proving that $\Gamma$ is simple (and clearly infinite, as it contains $S$).

Each of $S$ and $L$ acts freely on the vertices of its product of trees while preserving the bipartition of every factor. Any nontrivial finite-order element would fix a vertex in each tree factor \cite[Chapter~I]{Serre} and thus a vertex of the product, so both $S$ and $L$ are torsion-free. Likewise, any finite subgroup of $\Gamma$ fixes a vertex of $Y$, hence lies in a conjugate of $S$ or $L$, and must therefore be trivial. Thus $\Gamma$ is torsion-free.

\smallskip
\noindent\emph{A finite classifying space.}
Form the quotient complexes
\[
  Z_S=S\backslash(T_a\times T),\qquad
  Z_L=L\backslash(X_5\times X_{13}\times X_{17}),\qquad
  Z_H=H\backslash T .
\]
Each action is proper (every compact set meets only finitely many cells, and vertex stabilizers are trivial), and any setwise stabilizer of a cube fixes its vertices because factors and vertex types are preserved. Consequently, $Z_S$, $Z_L$, and $Z_H$ are classifying spaces; moreover, they are finite, having four, eight, and two vertices, respectively.

The fibers $\{o_a\}\times T$ and $X_5\times\{o_{13}\}\times\{o_{17}\}$ have stabilizer $H$ in $S$ and $L$, respectively, and in each product any two translates of the fiber are either identical or disjoint. Hence we obtain cellular embeddings of $Z_H$ into $Z_S$ and $Z_L$ realizing the inclusions of $H$. Gluing the two ends of $Z_H\times[0,1]$ to $Z_S$ and $Z_L$ along these embeddings produces a finite three-dimensional CW complex $Z$ whose fundamental group is $\Gamma$ by van Kampen's theorem \cite[Section~1.2]{Hatcher}.

By the normal form theorem, $S$, $L$, and $H$ all inject into $\Gamma$. In the universal cover $\widetilde Z$, the preimages of $Z_S$ and $Z_L$ therefore decompose into copies of $T_a\times T$ (indexed by $\Gamma/S$) and $X_5\times X_{13}\times X_{17}$ (indexed by $\Gamma/L$), joined by copies of $T\times[0,1]$ (indexed by $\Gamma/H$) according to the incidence pattern of $Y$. The union over any finite subtree of $Y$ is contractible, being built inductively by attaching a leaf space and its cylinder along a contractible subcomplex via cofibrations. Since the image of any sphere in $\widetilde Z$ lies in a finite subcomplex \cite[Proposition~A.1]{Hatcher} and hence in the union over a finite subtree, Whitehead's theorem \cite[Section~4.1]{Hatcher} implies that $\widetilde Z$ is contractible. Thus $Z$ is a finite classifying space for $\Gamma$, so $\Gamma$ is finitely presented and $\cd_{\Z}\Gamma\le3$.

\smallskip
\noindent\emph{The lower bound.}
Inside the Gaussian subfield $\Q(\si)$, consider the elements
\[
              \lambda_5=1+2\si,\qquad
              \lambda_{13}=3+2\si,\qquad
              \lambda_{17}=1+4\si .
\]
These are Gaussian primes of distinct norms, none of which is associate to its conjugate, and their projective squares belong to $L$ and commute. For each $r\in\{5,13,17\}$, the difference between the $\lambda_r$-adic and $\bar\lambda_r$-adic valuations vanishes on $\Q^\times$ and thus descends to $\Q(\si)^\times/\Q^\times$. Evaluating these three valuation differences on $\lambda_5^2,\lambda_{13}^2,\lambda_{17}^2$ produces the matrix $2I_3$. Therefore, their projective classes generate a subgroup isomorphic to $\Z^3$ inside $L$, and hence inside $\Gamma$. Monotonicity of cohomological dimension gives $3\le\cd_{\Z}\Gamma$, completing the proof.
\end{proof}

\begin{samepage}
\begin{remark}
Counting cells provides an alternative way to see that the cohomological dimension cannot be smaller than three. When a group acts freely on a product of trees of degrees $d_1,\dots,d_s$ with $v$ vertex orbits while preserving each factor and its vertex types, counting incident vertex--cube pairs shows that the quotient contains $v\prod_{i\in I} d_i/2^{|I|}$ cubes in directions $I\subseteq\{1,\dots,s\}$, giving Euler characteristic $v\prod_{i=1}^s(1-d_i/2)$. For our complex $Z$, we obtain
\[
          \chi(Z)=\chi(Z_S)+\chi(Z_L)-\chi(Z_H)
                 =16-768-(-4)=-748 .
\]
Since $\Gamma$ is nonabelian and simple, its abelianization vanishes, so the rational Betti numbers of $Z$ satisfy $b_3=749+b_2$; in particular, $H^3(\Gamma,\Q)\ne0$.
\end{remark}
\end{samepage}

\section*{Declaration of AI use}

We used OpenAI's 6.3 Astra to assist with the review of the manuscript.


\begin{thebibliography}{99}

\bibitem{Brown}
K.~S. Brown, \emph{Cohomology of Groups}, Graduate Texts in Mathematics \textbf{87}, Springer-Verlag, New York, 1982. \doi{10.1007/978-1-4684-9327-6}.

\bibitem{BMan}
M. Burger and S. Mozes, \emph{Finitely presented simple groups and products of trees}, C. R. Acad. Sci. Paris S\'er. I Math. \textbf{324} (1997), 747--752. \doi{10.1016/S0764-4442(97)86938-8}.

\bibitem{BM1}
M. Burger and S. Mozes, \emph{Groups acting on trees: from local to global structure}, Publ. Math. Inst. Hautes \'Etudes Sci. \textbf{92} (2000), 113--150. \doi{10.1007/BF02698915}.

\bibitem{BM2}
M. Burger and S. Mozes, \emph{Lattices in product of trees}, Publ. Math. Inst. Hautes \'Etudes Sci. \textbf{92} (2000), 151--194. \doi{10.1007/BF02698916}.

\bibitem{CFP}
J.~W. Cannon, W.~J. Floyd and W.~R. Parry, \emph{Introductory notes on Richard Thompson's groups}, Enseign. Math. (2) \textbf{42} (1996), 215--256. \doi{10.5169/seals-87877}.

\bibitem{CS}
D. Creutz and Y. Shalom, \emph{A normal subgroup theorem for commensurators of lattices}, Groups Geom. Dyn. \textbf{8} (2014), 789--810. \doi{10.4171/GGD/248}.

\bibitem{Hatcher}
A. Hatcher, \emph{Algebraic Topology}, Cambridge University Press, Cambridge, 2002.

\bibitem{Higman}
G. Higman, \emph{A finitely generated infinite simple group}, J. London Math. Soc. \textbf{26} (1951), 61--64. \doi{10.1112/jlms/s1-26.1.61}.

\bibitem{HL}
J. Hyde and Y. Lodha, \emph{Finitely presented simple left-orderable groups in the landscape of Richard Thompson's groups}, Ann. Sci. \'Ec. Norm. Sup\'er. (4) \textbf{58} (2025), 419--432. \doi{10.24033/asens.2608}.

\bibitem{IS}
S.~V. Ivanov and P.~E. Schupp, \emph{A remark on finitely generated subgroups of free groups}, in \emph{Algorithmic Problems in Groups and Semigroups} (J.-C.~Birget, S.~Margolis, J.~Meakin and M.~Sapir, eds.), Trends in Mathematics, Birkh\"auser, Boston, 2000, 139--142. \doi{10.1007/978-1-4612-1388-8_7}.

\bibitem{K}
E.~I. Khukhro and V.~D. Mazurov (eds.), \href{https://kourovkanotebookorg.wordpress.com/}{\emph{Unsolved Problems in Group Theory. The Kourovka Notebook}}, No.~21, Sobolev Institute of Mathematics, Novosibirsk, 2026.

\bibitem{Neu}
P.~M. Neumann, \emph{The SQ-universality of some finitely presented groups}, J. Austral. Math. Soc. \textbf{16} (1973), 1--6. \doi{10.1017/S1446788700013859}.

\bibitem{Pet}
N. Petrosyan, \emph{Simple groups with strong fixed-point properties}, Bull. Lond. Math. Soc. \textbf{58} (2026), no.~1, e70211, 8 pp. \doi{10.1112/blms.70211}.

\bibitem{Radu}
N. Radu, \emph{New simple lattices in products of trees and their projections}, with an appendix by P.-E.~Caprace, Canad. J. Math. \textbf{72} (2020), 1624--1690. \doi{10.4153/S0008414X19000506}.

\bibitem{Rat}
D. Rattaggi, \emph{A finitely presented torsion-free simple group}, J. Group Theory \textbf{10} (2007), 363--371. \doi{10.1515/JGT.2007.028}.

\bibitem{RSV}
N. Rungtanapirom, J. Stix and A. Vdovina, \emph{Infinite series of quaternionic $1$-vertex cube complexes, the doubling construction, and explicit cubical Ramanujan complexes}, Internat. J. Algebra Comput. \textbf{29} (2019), 951--1007. \doi{10.1142/S0218196719500371}.

\bibitem{Serre}
J.-P. Serre, \emph{Trees}, translated from the French by J. Stillwell, Springer-Verlag, Berlin--New York, 1980. \doi{10.1007/978-3-642-61856-7}.

\end{thebibliography}
\end{document}